\documentclass[reqno,12pt]{amsart}
\usepackage{amsfonts}
\usepackage{upgreek}
\usepackage{bbm}
\usepackage{amsmath}
\usepackage{amssymb}
\usepackage{enumitem}
\numberwithin{equation}{section}
\usepackage{indentfirst}
\usepackage{color}
\usepackage{mathrsfs}
\usepackage[all]{xy}
\usepackage{tikz}
\xyoption{all}

\def\Hom{\mbox{\rm Hom}}

\def\mod{\mbox{\rm mod}\,}

\def\End{\mbox{\rm End}}

\theoremstyle{plain}
\newtheorem{theorem}{\bf Theorem}[section]
\newtheorem{lemma}[theorem]{\bf Lemma}
\newtheorem{corollary}[theorem]{\bf Corollary}
\newtheorem{proposition}[theorem]{\bf Proposition}

\theoremstyle{definition}
\newtheorem{definition}[theorem]{\bf Definition}
\newtheorem{remark}[theorem]{\bf Remark}
\newtheorem{example}[theorem]{\bf Example}

\newcommand{\bt}{\begin{theorem}}
\newcommand{\et}{\end{theorem}}
\newcommand{\bl}{\begin{lemma}}
\newcommand{\el}{\end{lemma}}
\newcommand{\bd}{\begin{definition}}
\newcommand{\ed}{\end{definition}}
\newcommand{\bc}{\begin{corollary}}
\newcommand{\ec}{\end{corollary}}
\newcommand{\bp}{\begin{proof}}
\newcommand{\ep}{\end{proof}}
\newcommand{\bx}{\begin{example}}
\newcommand{\ex}{\end{example}}
\newcommand{\br}{\begin{remark}}
\newcommand{\er}{\end{remark}}
\newcommand{\be}{\begin{equation}}
\newcommand{\ee}{\end{equation}}
\newcommand{\ba}{\begin{align}}
\newcommand{\ea}{\end{align}}
\newcommand{\bn}{\begin{enumerate}}
\newcommand{\en}{\end{enumerate}}
\newcommand{\bcs}{\begin{cases}}
\newcommand{\ecs}{\end{cases}}

\makeatletter
\renewcommand{\section}{\@startsection{section}{1}{0mm}
  {-\baselineskip}{0.5\baselineskip}{\bf\leftline}}
\makeatother

\begin{document}

\title[Silting and \(\tau_{[d]}\)-Tilting via Extended Hearts of ST-Pairs]{Silting and \(\tau_{[d]}\)-Tilting via Extended Hearts of ST-Pairs}
\author{Liangwei Huang and Haicheng Zhang}
\address{Ministry of Education Key Laboratory of NSLSCS, School of Mathematical Sciences, Nanjing Normal University, Nanjing 210023, P.R.China}
\email{2524416777@qq.com (L. Huang)}
\email{zhanghc@njnu.edu.cn (H. Zhang)}


\begin{abstract}
Let $P$ be a presilting object in an idempotent complete algebraic triangulated
category, and assume that $P$ induces a $t$-structure and
$\operatorname{Hom}(P,X)$ is finite-dimensional for any object $X$.
For each positive integer $d$, we construct an isomorphism between the poset of basic
$(d+1)$-term silting objects with respect to $P$ and the poset of basic
$\tau_{[d]}$-tilting pairs over the $d$-truncated dg endomorphism algebra of $P$, and show that this poset is finite if and only if
every $s$-torsion class in the $d$-extended heart of $P$ is functorially finite,
equivalently, every bounded $t$-structure in the corresponding interval is algebraic.
\end{abstract}

\maketitle

\section{Introduction}
Let $\Lambda$ be a finite-dimensional algebra over a field.
Adachi, Iyama and Reiten~\cite{AIR14} introduced the $\tau$-tilting theory.
They showed that basic support $\tau$-tilting pairs
over $\Lambda$ parametrize (up to isomorphism) both basic two-term silting complexes over
$\Lambda$ and functorially finite torsion classes in $\mod \Lambda$.
The algebra $\Lambda$ is called $\tau$-tilting finite if it has only
finitely many basic $\tau$-tilting modules up to isomorphism.
Demonet, Iyama and Jasso~\cite{DIJ19} showed that $\Lambda$ is $\tau$-tilting finite precisely
when the two-term silting poset of $\Lambda$ is finite, equivalently,
when every torsion class in $\mod \Lambda$ is functorially finite.

For any positive integer $d$, the $d$-extended module category is introduced in \cite{G24} and \cite{Z24}, and is defined to be the full subcategory of $D^b(\mod \Lambda)$ consisting
of objects with cohomologies concentrated in degrees $-d+1,\ldots, 0$.
In the study of $(d+1)$-term silting complexes, the $d$-extended module category $d\text{-}\mod \Lambda$  plays a role analogous to that played by the module category $\mod \Lambda$ in the study of $2$-term silting complexes.
Gupta~\cite{G24} established an isomorphism of posets between the
isomorphism classes of basic $(d+1)$-term silting complexes over
$\Lambda$ and functorially finite $s$-torsion classes in
$d\text{-}\mod \Lambda$.
Zhou~\cite{Z24} introduced $\tau_{[d]}$-tilting pairs in
$d\text{-}\mod \Lambda$, and showed that basic
$\tau_{[d]}$-tilting pairs parametrize (up to isomorphism) both basic $(d+1)$-term silting
complexes over $\Lambda$ and functorially finite $s$-torsion pairs in
$d\text{-}\mod \Lambda$. For $d=1$, these bijections recover the correspondences
of Adachi--Iyama--Reiten \cite{AIR14}. Recently,
Huang and Zhang~\cite{HZ26} have established analogous bijections for
$d$-truncated proper non-positive dg algebras.

In a different direction, Iyama, J{\o}rgensen and Yang~\cite{IJY14}
extended the two-term correspondence to $\Hom$-finite and Krull--Schmidt triangulated categories with
a silting object $P$. The functor $\Hom(P,-)$ sends
each two-term silting object with respect to $P$ to the corresponding
support $\tau$-tilting module over $\mathrm{End}(P)$.
The main aim of this paper is to extend this correspondence to $(d+1)$-term silting
objects and determine when the resulting posets are finite.
Let $P$ be a presilting object in an idempotent complete algebraic triangulated
category $\mathcal T$, and assume that $P$ induces
a $t$-structure and $\operatorname{Hom}_{\mathcal T}(P,X)$
is finite-dimensional for any $X\in\mathcal T$.
Under these assumptions, $P$ determines an ST-pair
$(\mathcal C,\mathcal D)$ in the sense of Adachi, Mizuno and
Yang~\cite{AMY19}.
Choose a dg enhancement $\mathcal A$ of $\mathcal T$ and set
$E=\mathrm{End}_{\mathcal A}(P)$. The dg analogue of
$\Hom_{\mathcal T}(P,-)$ is the triangle functor
$F:\mathcal T\to D(E)$ defined by
$F(X)=\Hom_{\mathcal A}(P,X)$ for any $X\in\mathcal{T}$.
Keller \cite{Kel06} showed that $F$ restricts to a triangle
equivalence from $\mathcal C$ to $\operatorname{per}(E)$.
We show that $F$ also restricts to a triangle equivalence
from $\mathcal D$ to $D_{\mathrm{fd}}(E)$ (see Proposition~3.3).
If $\mathcal C\subseteq\mathcal D$, then $E$ is proper and $F$ induces
an equivalence of ST-pairs between $(\mathcal C,\mathcal D)$ and
$(\operatorname{per}(E),D_{\mathrm{fd}}(E))$ (see Corollary~\ref{CDequperDfd}).

The functor $\Hom_{\mathcal T}(P,-)$ in the two-term
correspondence is naturally isomorphic to $H^0\circ F$.
For $(d+1)$-term silting objects, we replace $H^0$ by the truncation
$H^{[-d+1,0]}$. Let $E_d=H^{[-d+1,0]}(E)$ be the $d$-truncation of $E$.
In Theorem~\ref{sisotau}, we show that $H^{[-d+1,0]}\circ F$ induces
an isomorphism of posets between the isomorphism classes of basic
$(d+1)$-term silting objects with respect to $P$ and basic
$\tau_{[d]}$-tilting pairs over $E_d$,
which allows us to extend the finiteness criteria of
Demonet--Iyama--Jasso~\cite{DIJ19} and Adachi--Mizuno--Yang~\cite{AMY19} to any positive integer $d$.
In Corollary~\ref{finiteness}, we show that the two posets are finite
precisely when every $s$-torsion class in the $d$-extended heart of $P$
is functorially finite, equivalently, when every bounded $t$-structure
in the corresponding interval is algebraic, and also
two further equivalent conditions are provided.

The paper is organized as follows: in Section~2 we recall some preliminaries on dg algebras, $t$-structures and ST-pairs. Section 3 is devoted to studying the ST-pair
associated with $P$ and its extended hearts.
Then we establish the correspondence between
$(d+1)$-term silting objects with respect to $P$ and
$\tau_{[d]}$-tilting pairs over the $d$-truncated dg endomorphism algebra of $P$
via functorially finite $s$-torsion classes in
the $d$-extended heart of $P$ and derive the finiteness criteria in Section~4.

In this paper, let $\mathcal{T}$ be an additive category.
For any collection $\mathcal{X}$ consisting of some objects in $\mathcal{T}$,
we denote by $\mathrm{add}(\mathcal{X})$ the \textit{additive closure} of $\mathcal{X}$ in $\mathcal{T}$,
which is defined to be the full subcategory of $\mathcal{T}$ consisting of direct summands of finite direct sums of objects in $\mathcal{X}$.
We write $\mathrm{add}(\mathcal{X}$) as $\mathrm{add}(X)$ if $\mathcal{X}$ consists of a single object $X$.
When we say that $\mathcal{X}$ is a subcategory of $\mathcal{T}$,
we always assume that $\mathcal{X}$ is full and satisfies $\mathcal{X} =\mathrm{add}(\mathcal{X})$.
For any two subcategories $\mathcal{X}$ and $\mathcal{Y}$ of $\mathcal{T}$,
we write $\Hom_{\mathcal{T}}(\mathcal{X},\mathcal{Y}) = 0$ to mean that
$\Hom_{\mathcal{T}}(X,Y) = 0$ for any $X \in \mathcal{X}$ and $Y \in \mathcal{Y}$.
The analogous conventions apply to the notations $\operatorname{Hom}_{\mathcal{T}}(\mathcal{X},Y) = 0$ and $\operatorname{Hom}_{\mathcal{T}}(X,\mathcal{Y}) = 0$
for any fixed objects $X$ and $Y$ in $\mathcal{T}$.
For simplicity of notation, we omit the subscript $\mathcal{T}$ from $\Hom_{\mathcal{T}}(X,Y)$ and simply write $\Hom(X,Y)$ when no confusion arises.

\section{Preliminaries}
In this section, we introduce notations and recall some fundamental notions.
Let $\mathcal{T}$ be a triangulated category with the suspension functor denoted by $[1]$.

For any subset \(I\subseteq\mathbb Z\) and subcategory \(\mathcal X\)
of \(\mathcal T\), set
\[
\begin{aligned}
  {}^{\perp_I}\mathcal X
  &:= \{Y\in\mathcal T \mid
        \operatorname{Hom}(Y,\mathcal X[i])=0
        \text{ for all } i\in I\},\\
  \mathcal X^{\perp_I}
  &:= \{Y\in\mathcal T \mid
        \operatorname{Hom}(\mathcal X,Y[i])=0
        \text{ for all } i\in I\}.
\end{aligned}
\] They are denoted by $ {}^{\perp_I} X$ and  $X^{\perp_I}$ when $\mathcal{X}={\rm add}(X)$ for some object $X\in\mathcal{T}$.
For any \(n\in\mathbb Z\), we use \(>n\), \(<n\), \(\geq n\),
\(\leq n\), and \(\neq n\) to denote the corresponding subsets of
\(\mathbb Z\), and \(n\) to denote the singleton set \(\{n\}\).
For an object $X$ of $\mathcal{T}$, we also write $\mathcal{T}_X^{\leq n}$ and $\mathcal{T}_X^{\geq n}$ for \( X^{\perp_{>n}}\) and \(X^{\perp_{<n}}\),
respectively.

For any subcategories $\mathcal X$ and $\mathcal Y$ of $\mathcal T$, denote
by $\mathcal X\ast\mathcal Y$ the class of all objects $Z$ which admit a triangle $X\to Z\to Y\to X[1]$ for some $X\in\mathcal X$ and $Y\in\mathcal Y$.
Denote by $\mathbf{thick}_{\mathcal T}(\mathcal X)$
the smallest thick subcategory of $\mathcal T$ containing
$\mathcal X$.
A subcategory $\mathcal B$ of $\mathcal T$ is called \textit{extension-closed} if
$\mathcal B\ast\mathcal B\subseteq\mathcal B$.
In this case, $\mathcal B$
inherits an extriangulated structure by \cite[Remark 2.18]{NP19}, with the  $\mathbb E$-extension defined by
$\mathbb E(X,Y)=\operatorname{Hom}(X,Y[1])$
for any $X,Y \in \mathcal{B}$.
Moreover, a sequence
$Y\xrightarrow{f}Z\xrightarrow{g}X\overset{\delta}{\dashrightarrow}$
with $X,Y,Z \in \mathcal{B}$ is an extriangle in $\mathcal B$ if and only if
$Y\xrightarrow{f}Z\xrightarrow{g}X\xrightarrow{\delta}Y[1]$
is a triangle in $\mathcal T$.
Let $\mathcal X$ be a subcategory of $\mathcal B$,
an object $U\in\mathcal X$ is {\em $\mathbb E$-projective} in $\mathcal X$
if $\mathbb E(U,X)=0$ for all $X\in\mathcal X$;
in addition, if for each \(X\in\mathcal X\), there is an
\(\mathbb E\)-triangle
$ X' \longrightarrow U_X \longrightarrow X \dashrightarrow$
 in \(\mathcal B\) such that \(X'\in\mathcal X\) and \(U_X\in {\rm add}(U)\), then
 \(U\) is called an {\em \(\mathbb E\)-projective generator} of
\(\mathcal X\) .

Throughout the paper, $\mathbb{K}$ is a field.
Let $A$ be a dg $\mathbb{K}$-algebra. Write $\mathcal{C}_{dg}(A)$ for the dg category of right dg $A$-modules,
and let $K(A):=H^{0}(\mathcal{C}_{dg}(A))$ be its homotopy category.
The derived category $D(A)$ is the localization of $K(A)$
with respect to quasi-isomorphisms, and let $\pi_A:K(A)\to D(A)$ be the canonical localization functor.
We denote by $D_{\mathrm{fd}}^{-}(A)$ the full subcategory of $D(A)$
consisting of dg $A$-modules $M$ such that $H^i(M)$ is finite-dimensional
for all $i\in\mathbb Z$ and vanishes for $i\gg 0$.
We write $D_{\mathrm{fd}}(A)$ for the full subcategory of $D(A)$
consisting of dg $A$-modules with finite-dimensional total cohomology
and set $\mathrm{per}(A):={\bf thick}_{D(A)}(A)$.

\begin{definition}
 For a dg $\mathbb{K}$-algebra $A$,
  \begin{enumerate}
    \item it is called \textit{locally finite} if $H^i(A)$ is finite-dimensional for any $i\in\mathbb{Z}$;
    \item it is called \textit{proper} if the total cohomology $H^*(A)$ of $A$ is finite-dimensional;
    \item it is called \textit{connective} if $H^i(A)=0$ for any $i>0$;
    \item it is called \textit{non-positive} if $A^i=0$ for any $i>0$.
  \end{enumerate}
\end{definition}

Recall that an object $P$ of a triangulated category $\mathcal T$ is
\textit{presilting} if $\Hom_{\mathcal T}(P,P[i])=0$ for all $i>0$.
A presilting object $P$ is {\em silting} if
${\bf thick}_{\mathcal T}(P)=\mathcal T$.
Let $P$ be a presilting object of $\mathcal T$.
For integers $i\leq j$, set
\[
  P^{[i,j]}:=\mathrm{add}(P)[i]\ast
  \mathrm{add}(P)[i+1]\ast\cdots\ast
  \mathrm{add}(P)[j].
\]
For each integer $d\geq 1$, a silting object $S$ of
${\bf thick}_{\mathcal T}(P)$ is called $(d+1)$-term
with respect to $P$ if $S\in P^{[0,d]}$.
For any $X,Y\in\mathcal T$, we write $X\geq Y$ if
$\Hom_{\mathcal T}(X,Y[i])=0$ for all $i>0$.
When ${\bf thick}_{\mathcal T}(P)$ is a Krull--Schmidt
category, we denote by $(d+1)\text{-}\mathrm{silt}\,P$ the poset
of isomorphism classes of basic $(d+1)$-term silting objects
with respect to $P$, ordered by the above relation.

Let us recall the notions of $t$-structures and $t$-exact functors according to \cite[1.3.1 and 1.3.16]{BBD}.
Given a pair $t=(\mathcal T^{\leq 0},\mathcal T^{\geq 0})$ of subcategories of $\mathcal T$, set
$\mathcal T^{\leq n}:=\mathcal T^{\leq 0}[-n]$ and $\mathcal T^{\geq n}:=\mathcal T^{\geq 0}[-n]$ for each $n\in\mathbb Z$,
then the pair $t$ is called a \textit{$t$-structure} on $\mathcal T$ if the
following conditions hold:

(i) $\mathcal T^{\leq 0}\subseteq\mathcal T^{\leq 1}$
  and $\mathcal T^{\geq 1}\subseteq\mathcal T^{\geq 0}$;
(ii) $\operatorname{Hom}_{\mathcal T}
  (\mathcal T^{\leq 0},\mathcal T^{\geq 1})=0$;
(iii) $\mathcal T=\mathcal T^{\leq 0}*
  \mathcal T^{\geq 1}$.
  
\noindent The subcategories $\mathcal T^{\leq 0}$ and
$\mathcal T^{\geq 0}$ are called the \textit{aisle} and
\textit{coaisle} of $t$, respectively.
The \textit{heart} of $t$ is the abelian category
$\mathcal H_t:=\mathcal T^{\leq 0}\cap\mathcal T^{\geq 0}$.
A $t$-structure $t=(\mathcal T^{\leq 0},\mathcal T^{\geq 0})$ is \textit{bounded} if
\[
  \mathcal T=\bigcup_{n\in\mathbb Z}\mathcal T^{\leq n}
  =\bigcup_{n\in\mathbb Z}\mathcal T^{\geq n}.
\]
A bounded $t$-structure $t$ is \textit{algebraic} if its heart
$\mathcal H_t$ is a length category with finitely many isomorphism
classes of simple objects.
For each $n\in\mathbb Z$, let $\sigma_t^{\leq n}$ and
$\sigma_t^{\geq n}$ denote the truncation functors associated
with $t$. We write
$H_t^n=\sigma_t^{\leq 0}\circ\sigma_t^{\geq 0}\circ[n]$
as the $n$-th cohomology functor with respect to $t$.

Let $\mathcal T'$ be a triangulated category equipped
with a $t$-structure $({\mathcal{T}'}^{\leq 0},{\mathcal{T}'}^{\geq 0})$.
A triangle functor $F\colon\mathcal T\to\mathcal{T}'$ is called
\textit{$t$-exact} if
$F(\mathcal T^{\leq 0})\subseteq{\mathcal{T}'}^{\leq 0}$ and $F(\mathcal T^{\geq 0})\subseteq{\mathcal{T}'}^{\geq 0}.$
It is easy to see that $t$-exact triangle functors commute with the truncation
functors up to natural isomorphisms.

\begin{definition}\cite[Definition 4.3]{AMY19}
  Let $\mathcal{T}$ be a $\mathbb{K}$-linear idempotent complete triangulated category.
  An \textit{ST-pair} in $\mathcal{T}$ is a pair $(\mathcal{C},\mathcal{D})$ of thick subcategories of $\mathcal{T}$ such that
  there exists a silting object $P$ of $\mathcal{C}$ satisfying the property that
  \begin{enumerate}[label=(ST\arabic*)]
    \item $\operatorname{Hom}_{\mathcal{T}}(P, X)$ is finite-dimensional for any object $X \in \mathcal{T}$,
    \item $(\mathcal{T}_P^{\leq 0}, \mathcal{T}_P^{\geq 0})$ is a $t$-structure on $\mathcal{T}$,
    \item $\mathcal{T} = \bigcup_{n \in \mathbb{Z}} \mathcal{T}_P^{\leq n}$ and $\mathcal{D} = \bigcup_{n \in \mathbb{Z}} \mathcal{T}_P^{\geq n}$.
\end{enumerate}
In this case, the triple $(\mathcal{C}, \mathcal{D}, P)$ is called an \textit{ST-triple} in $\mathcal{T}$.
\end{definition}

\begin{remark}\label{KS}
  Suppose that $(\mathcal{C},\mathcal{D}, P)$ is an ST-triple in $\mathcal{T}$.
  Then the following hold.
  \begin{enumerate}
  \item Both $\mathcal{C}$ and $\mathcal{D}$ are Hom-finite and Krull--Schmidt (cf. \cite[Remark 4.4(d)]{AMY19}).
  \item The functor $\Hom(P,-)$ restricts to an equivalence from
  the heart of $(\mathcal{T}_P^{\leq 0}, \mathcal{T}_P^{\geq 0})$ to $\mod \End_{\mathcal{T}}(P)$ (cf. \cite[Proposition 4.6(a)]{AMY19}).
  \item For any silting object $P'$ of $\mathcal{C}$,  $(\mathcal{C},\mathcal{D},P')$ is an ST-triple (cf. \cite[Proposition 5.2]{AMY19}).
  \end{enumerate}
\end{remark}

\begin{example}\label{loccST}\cite[Proposition 6.12(b)]{AMY19}
  Let $A$ be a locally finite connective dg $\mathbb{K}$-algebra.
  Then $({\rm per}(A),D_{\rm fd}(A),A)$ is an ST-triple in $D_{\rm fd}^{-}(A)$.
  In particular, the $t$-structure on $D_{\mathrm{fd}}^{-}(A)$ induced by $A$ is the standard one, i.e.,
  \[
  \begin{aligned}
  D^-_{\rm fd}(A)^{\leq 0}_{A}&=\{ M\in D^-_{\rm fd}(A) \mid H^i(M) = 0 \text{ for all } i>0\}=:D^-_{\rm fd}(A)^{\leq 0},\\
  D^-_{\rm fd}(A)^{\geq 0}_{A}&=\{ M\in D^-_{\rm fd}(A) \mid H^i(M) = 0 \text{ for all } i<0\}=:D^-_{\rm fd}(A)^{\geq 0}.
  \end{aligned}
  \]
  The zeroth cohomology functor $H^0$ induces an equivalence
  from the heart of this $t$-structure to $\mod H^0(A)$, and
  the restriction of this $t$-structure to $D_{\mathrm{fd}}(A)$
  is bounded and has the same heart.
\end{example}

\section{ST-pairs and dg endomorphism algebras}

From now on, let $\mathcal T$ be always a $\mathbb K$-linear idempotent complete
algebraic triangulated category admitting a basic presilting object
$P\in\mathcal T$ which satisfies the following conditions.
\begin{enumerate}[label=(P\arabic*)]
  \item $\Hom(P,X)$ is finite-dimensional for any $X\in\mathcal{T}$.
  \item $t_P:=(\mathcal{T}_P^{\leq 0}, \mathcal{T}_P^{\geq 0})$
is a $t$-structure on $\mathcal{T}$.
\end{enumerate}
Fix a positive integer $d$.
According to \cite{Z24}, the \textit{$d$-extended heart} of $t_P$ is defined as
\[
\mathcal{H}_P^{d}:=\mathcal{T}_P^{\leq 0}\cap\mathcal{T}_P^{\geq -d+1}.
\]
Since both $\mathcal{T}_P^{\leq 0}$ and $\mathcal{T}_P^{\geq -d+1}$ are closed under extensions, so is $\mathcal{H}_P^{d}$.
Thus, $\mathcal{H}_{P}^{d}$ becomes an extriangulated category.
In particular, for a locally finite connective dg $\mathbb{K}$-algebra $A$,
its $d$-\textit{extended module category} is the $d$-extended heart of the standard $t$-structure on $D^-_{\rm fd}(A)$:
\[
\mathcal{H}_A^d=
 \{M\in D^-_{\rm fd}(A) \mid H^i(M) = 0 \text{ for any } i<-d+1 \text{ or } i>0\} =:d\text{-}\mod A.
\]

In what follows, we set $\mathcal{C}:={\bf thick}_{\mathcal{T}}(P)$,
$\mathcal K:=\{X\in\mathcal T \mid \Hom(P,X[i])=0\text{ for }i\gg 0\}$
and
$\mathcal D:=
\{
X\in\mathcal T \mid \bigoplus_{i\in\mathbb Z}\Hom(P,X[i]) \text{ is finite-dimensional}
\}.$
By definition, $P$ is a silting object of $\mathcal{C}$, and $\mathcal{K, \mathcal{D}}$ are two thick subcategories of $\mathcal{T}$.

\begin{remark}\label{confandST}
(1) Note that, by {\rm (P1)}, the full subcategory of $\mathcal{T}$ consisting of
    all objects $Y\in\mathcal{T}$ such that $\Hom(Y,X)$ is finite-dimensional for any $X\in \mathcal{T}$
    is a thick subcategory of $\mathcal{T}$ containing $P$.
    Then for any $C\in\mathcal{C}$ and $X\in\mathcal{T}$, $\Hom(C,X)$ is finite-dimensional.
    In particular, ${\rm add}(C)$ is contravariantly finite in $\mathcal{T}$.
    By \cite[Proposition 2.20]{AI12},
    every silting subcategory of $\mathcal{C}$ is of the form $\mathrm{add}(C)$ for
    some object $C\in\mathcal{C}$, and thus is contravariantly finite in $\mathcal{T}$.

(2) It is straightforward to verify that the $t$-structure $t_P$ on $\mathcal{T}$ restricts to
    a $t$-structure
    \[
    (\mathcal{K}_P^{\leq 0}, \mathcal{K}_P^{\geq 0})=(\mathcal{T}_P^{\leq 0}, \mathcal{T}_P^{\geq 0}\cap\mathcal{K})
    \]
    on $\mathcal{K}$ satisfying the axiom \rm{(ST3)}.
    Since \rm{(ST1)} follows directly from \rm{(P1)}, we conclude that $(\mathcal{C},\mathcal{D},P)$ is an ST-triple in $\mathcal{K}$.
    Moreover, the $d$-extended heart of this $t$-structure on \(\mathcal{K}\) is still given by
    $\mathcal{T}_P^{\leq 0}\cap\mathcal{T}_P^{\geq -d+1}\cap\mathcal{K}=\mathcal{H}_P^{d}.$
\end{remark}

Since $\mathcal{T}$ is algebraic, we can assume that $\mathcal{T}=H^{0}\mathcal{A}$
for some pretriangulated dg $\mathbb{K}$-category $\mathcal{A}$.
Let $E:={\rm End}_{\mathcal{A}}(P)$ be the dg endomorphism algebra of $P$.
Note that
\begin{equation}\label{Hhom}
H^i(E)\cong \Hom_{\mathcal{T}}(P,P[i])
\end{equation}
for any $i\in \mathbb{Z}$, and thus $E$ is a locally finite connective dg $\mathbb{K}$-algebra.
By \cite[Theorem 3.8(b)]{Kel06}, there exists a dg functor
\begin{equation*}
  \Hom_{\mathcal{A}}(P,-):\mathcal{A}\to\mathcal{C}_{dg}(E)
\end{equation*}
sending $P$ to $E$, as well as an isomorphism of dg $E$-modules
\begin{equation*}
  \Hom_{\mathcal{A}}(P,Y)\cong
  \Hom_{\mathcal{C}_{dg}(E)}(E,\Hom_{\mathcal{A}}(P,Y))=
  \Hom_{\mathcal{C}_{dg}(E)}(\Hom_{\mathcal{A}}(P,P),\Hom_{\mathcal{A}}(P,Y))
\end{equation*}
for any $Y\in\mathcal{T}$.
This functor induces a triangle functor
\[
F:\mathcal{T}\xrightarrow{H^0({\rm Hom}_{\mathcal{A}}(P,-))}K(E)\xrightarrow{\pi_E}D(E).
\]
Moreover, for any $X\in\mathcal C$ and $Y\in\mathcal T$,
the functor $F$ induces an isomorphism
\begin{equation}\label{ffC}
    \Hom_{\mathcal{T}}(X,Y)\cong \Hom_{D(E)}(F(X),F(Y)).
\end{equation}
In particular, the restriction of $F$ to $\mathcal{C}$ is a triangle equivalence
\begin{equation}\label{perequ}
\mathcal{C}\xrightarrow{\sim}{\rm per}(E).
\end{equation}

\begin{lemma}\label{ffD}
For any $X\in\mathcal K$ and $Y\in\mathcal D$, the functor $F$
induces an isomorphism
\[
 \Hom_{\mathcal{T}}(X,Y)\cong\Hom_{D(E)}(F(X),F(Y)).
\]
\end{lemma}

\begin{proof}
  Since $(\mathcal{C},\mathcal{D},P)$ is an ST-triple in $\mathcal{K}$,
  there exists $n>0$ such that $X\in \mathcal{K}^{\leq n}_P$ and $Y\in\mathcal{K}^{\geq -n}_P$.
  By \cite[Lemma 4.2]{AMY19}, we have a triangle
  \begin{equation}\label{QXX}
  Q\to X\to X'\to Q[1]\end{equation}
  with $Q\in P^{[-n,n+1]}\subseteq \mathcal{C}$ and $X'\in \mathcal{K}^{\leq -n-2}_P$.
  Note that
  \[
  H^i(F(X))=H^i(\Hom_{\mathcal{A}}(P,X))\cong\Hom_{\mathcal{T}}(P,X[i])
  \]
  and $(D(E)^{\leq 0}_E,D(E)^{\geq 0}_E)$ is exactly the standard $t$-structure $(D(E)^{\leq 0},D(E)^{\geq 0})$ on $D(E)$.
  It follows that the triangulated functor $F$ is $t$-exact.
  Thus $F(X')\in D(E)^{\leq -n-2}$ and we obtain a triangle
  \begin{equation}\label{FQXX} F(Q)\to F(X)\to F(X')\to F(Q)[1]\end{equation}
  on $D(E)$.
  Applying $\operatorname{Hom}_{\mathcal T}(-,Y)$ and
  $\operatorname{Hom}_{D(E)}(-,F(Y))$ to the triangles \eqref{QXX} and \eqref{FQXX}, respectively,
  we obtain the following commutative diagram with exact rows,
  where the vertical maps are induced by $F$.
  \[
  \xymatrix@C=0.7pc{
    \Hom(X',Y)\ar[r]\ar[d]&\Hom(X,Y)\ar[r]\ar[d]&\Hom(Q,Y)\ar[r]\ar[d]&\Hom(X'[-1],Y)\ar[d]\\
    \Hom(F(X'),F(Y))\ar[r]&\Hom(F(X),F(Y))\ar[r]&\Hom(F(Q),F(Y))\ar[r]&\Hom(F(X')[-1],F(Y))
  }
  \]
  Noting that the four corner terms vanish, and the morphism in the third column is an isomorphism by \eqref{ffC},
  we obtain the desired isomorphism.
\end{proof}

\begin{proposition}\label{DequDfd}
The functor $F$ restricts to a $t$-exact triangle equivalence
\[
  F|_{\mathcal D}:
  \mathcal D \xrightarrow{\sim} D_{\mathrm{fd}}(E),
\]
where $\mathcal D$ is equipped with the $t$-structure induced by $P$
and $D_{\mathrm{fd}}(E)$ with its standard $t$-structure.
\end{proposition}

\begin{proof}
For each $Y\in\mathcal T$ and $i\in\mathbb Z$, there is a natural
isomorphism
\[
  H^i(F(Y)) \cong \operatorname{Hom}_{\mathcal T}(P,Y[i]).
\]
Thus $Y\in\mathcal D$ if and only if
$F(Y)\in\mathcal D_{\mathrm{fd}}(E)$, and the restriction
$F|_{\mathcal D}$ is $t$-exact.
Since $\mathcal D\subseteq\mathcal K$, Lemma \ref{ffD} shows that
$F|_{\mathcal D}$ is fully faithful.

It remains to prove the essential surjectivity.
Under the identification
$H^0(E)\cong\operatorname{End}_{\mathcal T}(P)$,
the isomorphism above in degree zero identifies
$H^0\circ F$ on $\mathcal H_P^1$ with
$\operatorname{Hom}_{\mathcal T}(P,-)$.
By Remark \ref{KS}(2), the latter functor is an equivalence onto
$\mod H^0(E)$.
Since $H^0$ also induces an equivalence
$1\text{-}\mod E\xrightarrow{\sim}\mod H^0(E)$,
the essential image of $F|_{\mathcal D}$ contains $1\text{-}\mod E$.
Since $(D_{\rm fd}(E)^{\leq 0},D_{\rm fd}(E)^{\geq 0})$ is a bounded $t$-structure on $D_{\rm fd}(E)$,
we have
\[
D_{\rm fd}(E)=\bigcup_{p\leq q}(D_{\rm fd}(E)^{\leq q}\cap D_{\rm fd}(E)^{\geq p})
=\bigcup_{p\leq q}(1\text{-}\mod E)[-p]\ast\cdots\ast (1\text{-}\mod E)[-q].
\]
Then by \cite[Lemma II.3.4(b)]{Hap87},
it follows that $F|_{\mathcal{D}}$ is essentially surjective.
\end{proof}

Following \cite[Definition 6.2]{AMY19},
we say two ST-pairs $(\mathcal C_i,\mathcal D_i)$ in $\mathcal K_i$
$(i=1,2)$ are \emph{equivalent} if their thick closures
${\bf thick}_{\mathcal K_i}(\mathcal C_i\cup\mathcal D_i)$
are triangle equivalent.
In our setting, the following gives
a ``normal form" for ST-pairs $(\mathcal C,\mathcal D)$ with
$\mathcal C\subseteq\mathcal D$ in the sense of this equivalence.

\begin{corollary}\label{CDequperDfd}
Suppose that $\mathcal C\subseteq\mathcal D$.
Then $E$ is a proper connective dg algebra, and the ST-pair
$(\mathcal C,\mathcal D)$ is equivalent to the ST-pair
$(\operatorname{per}(E),\mathcal D_{\mathrm{fd}}(E))$
via the restriction $F|_{\mathcal D}$.
\end{corollary}

\begin{proof}
Since $P\in\mathcal C\subseteq\mathcal D$, by the definition of $\mathcal D$
and \eqref{Hhom}, we conclude that
\[
  \bigoplus_{i\in\mathbb Z} H^i(E)
  \cong
  \bigoplus_{i\in\mathbb Z}
  \operatorname{Hom}_{\mathcal T}(P,P[i])
\]
is finite-dimensional.
Thus $E$ is proper. Using Proposition \ref{DequDfd}, we get the desired equivalence.
\end{proof}

\begin{remark}
  In fact, for an ST-triple $(\mathcal{C}',\mathcal{D}',P')$
  in a $\mathbb{K}$-linear idempotent complete algebraic triangulated category $\mathcal{K}'$,
  it follows from \cite[Theorem 4.19]{AMY19} that
  \[
    \begin{aligned}
      \mathcal{D}'&=\{X\in\mathcal{K}' \mid \bigoplus_{i\in\mathbb{Z}}\Hom(C',X[i]) \text{ is finite-dimensional for any } C'\in\mathcal{C}'\}\\
                  &=\{X\in\mathcal{K}' \mid \bigoplus_{i\in\mathbb{Z}}\Hom(P',X[i]) \text{ is finite-dimensional}\}.
    \end{aligned}
  \]
  Therefore, Proposition \ref{DequDfd} and Corollary \ref{CDequperDfd} also hold for the ST-pair \((\mathcal{C}',\mathcal{D}')\).
\end{remark}

Let $\mathcal{H}^d$ be the $d$-extended heart of a $t$-structure on a triangulated category $\mathcal{T}'$.
By~\cite[Definition~3.1]{AET23} and~\cite[Corollary~1.10]{Z24},
a pair $(\mathcal X,\mathcal Y)$ of subcategories of $\mathcal H^d$ is called an $s$-\textit{torsion pair} if
the following conditions hold:

(S1) $\Hom_{\mathcal{T}'}(\mathcal{X},\mathcal{Y}[i])=0$ for any $i\leq 0$;
(S2) $\mathcal{H}^d=\mathcal{X}\ast\mathcal{Y}$.

\noindent In this case, we call \(\mathcal X\) an {\em \(s\)-torsion class} and
{\em \(\mathcal Y\) an \(s\)-torsion-free class}. Denote by
\(s\text{-}\mathrm{tors}\,\mathcal H^d\) the poset of \(s\)-torsion
classes in \(\mathcal{H}^d\), ordered by inclusions, and
\(\mathrm{f.}s\text{-}\mathrm{tors}\,\mathcal H^d\)  its subposet
of functorially finite \(s\)-torsion classes.

\begin{corollary}\label{TtoE}
  The functor $F$ restricts to an equivalence
  \[
  F|_{\mathcal{H}^d_P}:\mathcal{H}^d_P\xrightarrow{\sim}d\text{-}\mod E,
  \]
  which preserves $\mathbb E$-extensions.
  Moreover, it induces an isomorphism of posets
  \[
  {\rm \rm{f.}s\text{-}\rm{tors}}\,\mathcal{H}^d_P\xrightarrow{\sim}
  {\rm \rm{f.}s\text{-}\rm{tors}}\,d\text{-}\mod E.
  \]
\end{corollary}

By Corollary \ref{TtoE}, the extended heart associated with
\(P\) can be identified with the standard extended heart of \(E\).
We will show that this heart can also be realized over the \(d\)-truncation of \(E\) in the next section.

\section{$(d+1)$-term silting objects and $\tau_{[d]}$-tilting pairs}
In this section, let $A$ and $B$ be dg $\mathbb{K}$-algebras and $X$ a dg $A$-$B$-bimodule.
The dg functor
$(-)\otimes_{A}X:\mathcal{C}_{dg}(A)\to \mathcal{C}_{dg}(B)$ admits a left derived functor
\[
(-)\otimes^{L}_{A}X:D(A)\to D(B),
\]
whose right adjoint is the right derived functor
\[
R\Hom_{B}(X,-): D(B)\to D(A)
\]
of the dg functor $\Hom_{B}(X,-):\mathcal{C}_{dg}(B)\to\mathcal{C}_{dg}(A)$.
Given a homomorphism $f:A\to B$ of dg algebras,
we may view $B$ as either a dg $A$-$B$-bimodule $_AB_B$ or a dg $B$-$A$-bimodule $_BB_A$ via $f$.
This allows us to define the \textit{induction functor along} $f$
\[
f_{\ast}:=(-)\otimes^{L}_{A}{_AB_B}:D(A)\to D(B).
\]
Its right adjoint is the \emph{restriction functor along $f$}
\[
  f^{\ast} := R\Hom_B({}_A B_B,-): D(B) \to D(A),
  \quad M \mapsto M_A,
\]
where $M_A$ is $M$ viewed as a right dg $A$-module via $f$.
Since $B_B$ is compact in $D(B)$, by \cite[Lemma 6.2(a)]{Kel94}, we have the following natural isomorphisms
\[
  f^{\ast} \cong (-)\otimes_B^{L}\Hom_{B}(_AB_B,B_B)\cong(-)\otimes_B^{L}{}_B B_A.
\]
Hence, $f^{\ast}$ has a right adjoint $f_! := R\Hom_A({}_B B_A,-): D(A)\to D(B)$.

For each $n\in\mathbb Z$, let $\sigma^{\leq n}$ and $\sigma^{\geq n}$
denote the canonical truncation functors on cochain complexes.
We call the locally finite non-positive dg $\mathbb{K}$-algebra $E_0:=\sigma^{\leq 0}E$ the \textit{truncated dg endomorphism algebra of} $P$.
Since \(E\) is connective, the canonical inclusion $\iota:E_0\to E$ is a quasi-isomorphism of dg algebras.
By \cite[Corollary 2.13]{XYZ23}, the associated induction functor $\iota_{\ast}:D(E_0)\to D(E)$ is a triangulated equivalence
sending $E_0$ to $E$, with quasi-inverse $\iota^{\ast}:D(E)\to D(E_0)$.
This equivalence restricts to a triangulated equivalence between $D_{\rm fd}(E_0)$ and $D_{\rm fd}(E)$.
In particular, the functor $\iota^{\ast}$ restricts to an equivalence
\begin{equation}\label{EE0}
  \iota^{\ast}|_{d\text{-}{\rm mod}\,E}:d\text{-}\mod E\xrightarrow{\sim}d\text{-}\mod E_0,
\end{equation}
which preserves $\mathbb E$-extensions and induces an isomorphism of posets
\begin{equation}\label{EtoE0}
  {\rm f.}s\text{-}{\rm tors}\,d\text{-}\mod E\xrightarrow{\sim}
  {\rm f.}s\text{-}{\rm tors}\,d\text{-}\mod E_0.
\end{equation}
Since $E_0$ is a non-positive dg algebra, $I_d:=\sigma^{\leq-d}E_0$ is a two-sided dg ideal of $E_0$.
The dg quotient algebra $E_d:=\sigma^{\geq -d+1}E_0=E_0/I_d$ is called
the $d$-\textit{truncated dg endomorphism algebra of} $P$
(cf. \cite[Definition 1.20]{Moc26} and \cite[Definition 4.1]{LZ26}).
Hence, there is a short exact sequence of dg $E_0$-$E_0$-bimodules
\begin{equation}\label{zgzhxl}
  0\to I_d\to E_0\xrightarrow{\rho} E_d\to 0.
\end{equation}
Let $V\in D(E_0)$. Then $V\otimes_{E_0}^{\mathbf L}E_0\cong V$, $V\otimes_{E_0}^{\mathbf L}E_d\cong\rho^{\ast}\rho_{\ast}V$ in $D(E_0)$.
Applying $V\otimes_{E_0}^{\mathbf L}(-)$ to \eqref{zgzhxl} gives the triangle
\begin{equation}\label{unittri}
  V\otimes_{E_0}^{\mathbf L}I_d\to V
  \xrightarrow{\eta_V} \rho^{\ast}\rho_{\ast}V
  \to (V\otimes_{E_0}^{\mathbf L}I_d)[1],
\end{equation}
where $\eta_V$ is the unit of the adjoint pair $(\rho_{\ast},\rho^{\ast})$ (cf. \cite[(2.5)]{LZ26}).
The canonical projection $\rho$ is also a homomorphism of dg algebras.
Hence it induces the restriction functor $\rho^{\ast}:D(E_d)\to D(E_0)$ along $\rho$,
with the right adjoint $\rho_{!}:D(E_0)\to D(E_d)$.

Recall that $E_0$ is a locally finite non-positive dg $\mathbb{K}$-algebra,
so $E_d$ is a proper non-positive dg $\mathbb{K}$-algebra.
In particular, $\rho^{\ast}((E_d)_{E_d})\cong (E_d)_{E_0}\in D_{\rm fd}(E_0)$.
By Remark \ref{KS}(1) and Example \ref{loccST}, $D_{\rm fd}(E_0)$ is Hom-finite and Krull--Schmidt.
For any $X \in d\text{-}\mod E_0$, we have
\[
H^i(\rho_{!}(X)) \cong \Hom_{D(E_d)}(E_d, \rho_{!}(X)[i]) \cong \Hom_{D(E_0)}(\rho^{\ast}E_d, X[i]),
\]
and they are finite-dimensional for all $i\in\mathbb{Z}$.
When $E_0$ is proper, Mochizuki records the equivalence between
the $d$-extended hearts $d\text{-}\mod E_d$ and
$d\text{-}\mod E_0$ in~\cite[Remark~1.10]{Moc26},
and Liu and Zhou prove the full statement, including the $\Hom$
isomorphisms for $i\leq 1$, in~\cite[Proposition~2.1]{LZ26}.
The finite-dimensionality of $H^i(\rho_!X)$ established above allows us to apply Liu and Zhou's
proof in the present locally finite setting.

\begin{proposition}\label{E0Ed}
  The restriction functor $\rho^{\ast}$ induces an equivalence
  \[
  d\text{-}\mod E_d\xrightarrow{\sim}d\text{-}\mod E_0
  \]
  with the quasi-inverse
  $(\sigma^{\leq 0}\circ\rho_{!})|_{d\text{-}{\rm mod}\,E_0}:
  d\text{-}\mod E_0\xrightarrow{\sim}d\text{-}\mod E_d.$
  Moreover, for any $X,Y\in d\text{-}{\rm mod}\,E_d$ and $i\leq 1$, the functor $\rho^{\ast}$ induces a natural isomorphism
  \[
  \Hom_{D(E_d)}(X,Y[i]) \cong \Hom_{D(E_0)}(\rho^{\ast}X,\rho^{\ast}Y[i]).
  \]
\end{proposition}

Since $\rho^{\ast}$ is a triangle functor, the $\Hom$ isomorphisms for $i\leq 0$
in Proposition~\ref{E0Ed} show that
$\rho^{\ast}$ preserves and reflects {\rm (S1)}, and those for $i=1$  show that
$\rho^{\ast}$ preserves and reflects {\rm (S2)}.
Thus, we have the following.

\begin{corollary}\label{E0toEd}
The assignment $\mathcal X\mapsto\rho^{\ast}(\mathcal X)$ induces an
isomorphism of posets
\[
  {\rm f.}s\text{-}{\rm tors}\,d\text{-}\mod E_d\xrightarrow{\sim}
  {\rm f.}s\text{-}{\rm tors}\,d\text{-}\mod E_0.
  \]
\end{corollary}

Composing these equivalences gives a functor from the extended heart associated with \(P\) to that of \(E_d\).
Let us describe this functor in terms of the truncated dg $\Hom$ complex.
Set
\[
  L=\sigma^{\leq 0}\circ\rho_{!}\circ\iota^{\ast}\circ F:\mathcal{T}\to D(E_d).
\]
For simplicity, we write $\sigma_P^{\leq n}$ and
$\sigma_P^{\geq n}$ for $\sigma_{t_P}^{\leq n}$ and
$\sigma_{t_P}^{\geq n}$, respectively.

\begin{proposition}\label{funiso}
For any dg $E$-module $M$, $\sigma^{\geq-d+1}(\sigma^{\leq 0}M)$ carries a natural right $E_d$-module structure. 
This induces an additive functor
\[
H^{[-d+1,0]}:=\sigma^{\geq -d+1}\circ\sigma^{\leq 0}: D(E)\to D(E_d).
\]
Moreover, there are natural isomorphisms of additive functors
from $\mathcal T$ to $d\text{-}\mathrm{mod}\,E_d$
\begin{equation}\label{lgtgo}
  L\circ\sigma_P^{\geq -d+1}
  \cong H^{[-d+1,0]}\circ F
  \cong \sigma^{\geq -d+1}\circ\rho_*\circ\sigma^{\leq 0}
        \circ\iota^*\circ F.\end{equation}
\end{proposition}

\begin{proof}
  Let $M$ be a right dg $E$-module and regard it as a dg $E_0$-module via $\iota$.
  Since $E_0$ is non-positive, $\sigma^{\leq -d}M$ is a dg $E_0$-submodule of $\sigma^{\leq 0}M$ and
  $H^{[-d+1,0]}(M)$ is the corresponding quotient.
  Since $E_d=E_0/I_d$,
  it suffices to show that
  $(\sigma^{\leq 0}M)I_d\subseteq\sigma^{\leq -d}M,$
  where $(\sigma^{\leq 0}M)I_d$ denotes the dg $E_0$-submodule of $\sigma^{\leq 0}M$
  generated by all elements $xa$ with $x\in\sigma^{\leq 0}M$ and $a\in I_d$.
  Take homogeneous elements $x\in(\sigma^{\leq 0}M)^i$ and $a\in I_d^j$.
  Then $i\leq 0$ and $j\leq -d$.
  If $i+j<-d$, then $xa\in M^{i+j}=(\sigma^{\leq -d}M)^{i+j}$.
  If $i+j=-d$, then $i=0$ and $j=-d$, so $x\in Z^0(M)$ and $a\in Z^{-d}(E_0)$.
  Hence $xa$ is a cocycle and then belongs to $Z^{-d}(M)=(\sigma^{\leq -d}M)^{-d}$.
  This proves the inclusion and endows $H^{[-d+1,0]}(M)$ with a natural right dg $E_d$-module structure.
  The construction is additive and preserves quasi-isomorphisms,
  and thus it induces the asserted functor $D(E)\to D(E_d)$.
  
  Now, let $X\in\mathcal{T}$ and set $U:=\iota^{\ast}(F(\sigma_P^{\geq -d+1}X))$.
  Since $\iota^{\ast}\circ F$ is $t$-exact, it commutes with truncations.
  Thus, in $D(E_0)$, we have natural isomorphisms
  \begin{equation}\label{Lequ1}
      \sigma^{\leq 0}U=\sigma^{\leq 0}\iota^{\ast}(F(\sigma^{\geq -d+1}_PX))
      \cong(H^{[-d+1,0]}(FX))_{E_0}\cong \rho^{\ast}((H^{[-d+1,0]}(FX))_{E_d}).
  \end{equation}
  Since $\rho_!$ is right adjoint to the $t$-exact functor $\rho^{\ast}$,
  it follows from \cite[Proposition 1.3.17(iii)]{BBD} that
  $\rho_!$ sends $D(E_0)^{\geq 1}$ into $D(E_d)^{\geq 1}$.
  Applying the triangle functor $\rho_!$ to the truncation triangle
  \[
  \sigma^{\leq 0}U \to U \to \sigma^{\geq 1}U \to (\sigma^{\leq 0}U)[1]
  \]
  and taking cohomologies, we get the following exact sequence for each $i\in\mathbb{Z}$
  \[
  H^{i-1}(\rho_!(\sigma^{\geq 1}U))
  \to H^i(\rho_!(\sigma^{\leq 0}U))
  \to H^i(\rho_!U)
  \to H^i(\rho_!(\sigma^{\geq 1}U)).
  \]
  For $i\leq 0$, the outer terms vanish since $\rho_!(\sigma^{\geq 1}U)\in D(E_d)^{\geq 1}$.
  Hence the middle morphism is an isomorphism for any $i\leq 0$.
  It follows that the canonical morphism
  $\rho_!(\sigma^{\leq 0}U)\to \rho_!U$ induces an isomorphism
  \begin{equation}\label{Lequ2}
  \sigma^{\leq 0}\rho_!(\sigma^{\leq 0}U)
  \xrightarrow{\sim}
  \sigma^{\leq 0}\rho_!(U).
  \end{equation}
  By \rm{(P1)}, $H^i(FX)\cong \Hom_{\mathcal{T}}(P,X[i])$ is finite-dimensional for each $i$.
  So $(H^{[-d+1,0]}(FX))_{E_d}$ belongs to $d\text{-}\mod E_d$.
 Using \eqref{Lequ1}, \eqref{Lequ2} and Proposition \ref{E0Ed},
  we obtain that
  \[
  \begin{aligned}
    L(\sigma_P^{\geq -d+1}X)&=\sigma^{\leq 0}\rho_!(U)\cong\sigma^{\leq 0}\rho_!(\sigma^{\leq 0}U)\\
    &\cong \sigma^{\leq 0}\rho_{!}(\rho^{\ast}(H^{[-d+1,0]}(FX))_{E_d})\\
    &\cong (H^{[-d+1,0]}(FX))_{E_d}
  \end{aligned}
  \]
  and all these isomorphisms are natural on $X$.

  For the second isomorphism in \eqref{lgtgo}, let $V=\sigma^{\leq 0}\iota^*F(X)\in D(E_0)$.
  Since $E_0$ is non-positive, by \cite[Corollary 11.4.27]{Yek20},
  we obtain that $V\otimes^{\mathbf L}_{E_0}I_d$ lies in $D(E_0)^{\leq-d}$, since $V\in D(E_0)^{\leq 0}$ and $I_d\in D(E_0)^{\leq-d}$.
  Applying $H^0$ to \eqref{unittri}, we have $H^i(V)\cong H^{i}(\rho^{\ast}\rho_{\ast}V)$ for all $i\geq-d+1$.
  Thus the unit $\eta_V$ induces an isomorphism $\sigma^{\geq -d+1}(V)\xrightarrow{\sim}\sigma^{\geq -d+1}(\rho^{\ast}\rho_{\ast}V)$.
  Since $\rho^{\ast}$ commutes with truncations, we obtain natural isomorphisms
  \[
  \rho^{\ast}(H^{[-d+1,0]}(FX))_{E_d}
  \cong \sigma^{\geq -d+1}V
  \xrightarrow{\sim} \rho^{\ast}\sigma^{\geq -d+1}(\rho_{\ast}V).
  \]
  Since $\rho^{\ast}$ preserves the underlying complexes of $\mathbb K$-vector spaces
  and $(H^{[-d+1,0]}(FX))_{E_d}\in d\text{-}\mod E_d$,
  the above isomorphism shows that
  $\sigma^{\geq -d+1}(\rho_{\ast}V)$ also belongs to $d\text{-}\mod E_d$.
  Then the desired natural isomorphism follows from Proposition \ref{E0Ed}.
\end{proof}

Using \cite[Proposition~3.5]{HZ26}, Corollary \ref{TtoE}, \eqref{EE0},
Propositions \ref{E0Ed} and \ref{funiso}, we obtain the following.

\begin{corollary}\label{PequHd}
  The functor $H^{[-d+1,0]}\circ F$ induces an equivalence of categories
  \[
  \frac{P^{[0,d]}}{\mathrm{add}(P)[d]}\xrightarrow{\sim}d\text{-}\mod E_d.
  \]
\end{corollary}

\begin{lemma}\label{rhofull}
Let $U\in E_0^{[0,d]}$ and $V\in D(E_0)^{\leq 0}$. The canonical map
\[
  \Hom_{D(E_0)}(U,V[i])\to
  \Hom_{D(E_d)}(\rho_{\ast}U,\rho_{\ast}V[i]),
  \quad f\mapsto\rho_{\ast}(f),
\]
is surjective for $i=0$ and an isomorphism for $i>0$.
In particular, $\rho_{\ast}$ is full on $E_0^{[0,d]}$.
\end{lemma}

\begin{proof}
As in the proof of Proposition \ref{funiso}, we have
$V\otimes_{E_0}^{\mathbb L}I_d\in D(E_0)^{\leq -d}$.
Thus, for any $i\geq 1$ and $0\leq j\leq d$, we have
\[
  \operatorname{Hom}(E_0[j],(V\otimes_{E_0}^{\mathbb L}I_d)[i])
  \cong H^{i-j}(V\otimes_{E_0}^{\mathbb L}I_d)=0.
\]
It follows that $\operatorname{Hom}(U,(V\otimes_{E_0}^{\mathbb L}I_d)[i])=0$
for all $i\geq 1$.
Applying $\Hom(U,-)$ to the triangle \eqref{unittri},
we get that the map
\begin{equation}\label{smysmap}
  \Hom(U,V[i])
  \xrightarrow{{\rm Hom}(U,\eta_V[i])}
  \Hom(U,(\rho^{\ast}\rho_{\ast}V)[i])
\end{equation}
is surjective for $i=0$ and an isomorphism for $i>0$.
Under the adjunction $\rho_{\ast}\dashv\rho^{\ast}$, the map in \eqref{smysmap}
corresponds to the canonical map in the statement.
\end{proof}

Let $\tau_{[d]}$ be the Auslander--Reiten translation for
$d\text{-}\mod E_d$ constructed in \cite[Theorem 1.2]{MP25}.
Following~\cite{HZ26}, we define $\tau_{[d]}M:=\sigma^{\leq 0}(\nu(p(M))[-1])$, where $p(M)$ is the minimal
$\operatorname{add}(E_d)$-presentation of $M$ and $\nu$ is the
derived Nakayama functor.
According to \cite[Definitions 4.1, 4.4]{Z24} and \cite[Definitions 4.5(a), (b)]{HZ26}, a pair $(M,Q)$ with
$M\in d\text{-}\mathrm{mod}\,E_d$ and $Q\in\operatorname{add}(E_d)$
is {\em positive $\tau_{[d]}$-rigid} if
\[
  \Hom(M,\tau_{[d]}M[i])=0
  =\Hom(Q,M[i])
\]
for all $i\leq 0$. A pair $(M,Q)$ is {\em basic} if both $M$ and $Q$ are basic.

The following generalizes both the correspondence between two-term
presilting objects and $\tau$-rigid pairs in~\cite[Theorem~4.5]{IJY14}
and the correspondence between $(d+1)$-term presilting complexes
and positive $\tau_{[d]}$-rigid pairs over finite-dimensional
algebras in~\cite[Proposition~4.9]{Z24}.

\begin{proposition}\label{presilting-rigid}
Given a basic object $S\in P^{[0,d]}$, let $R[d]$ be the direct
sum of all indecomposable summands belonging to
$\operatorname{add}(P)[d]$ of $S$ . The assignment
\[
  S\mapsto
  (H^{[-d+1,0]}(F(S)),\,H^{[-d+1,0]}(F(R)))=:\varphi(S)
\]
induces a bijection between the isomorphism classes of basic presilting
objects in $P^{[0,d]}$ and basic positive
$\tau_{[d]}$-rigid pairs over $E_d$.
\end{proposition}

\begin{proof}
Let $\varphi(S)=(M,Q)$.
Write $S=S'\oplus R[d]$, where $S'$ has no nonzero direct
summands from $\mathrm{add}(P)[d]$.
Since $\sigma_P^{\geq -d+1}(R[d])=0$,
by Proposition \ref{funiso}, we have
$M\cong H^{[-d+1,0]}(F(S')).$
By \cite[Lemma 2.6]{IY18}, $P^{[0,d]}$ is closed under
direct summands. Since $\mathcal C$ is Krull--Schmidt,
so is $P^{[0,d]}$.
It follows from Corollary \ref{PequHd} that each basic $M\in d\text{-}\mod E_d$
has a unique (up to isomorphism) basic lift $S'\in P^{[0,d]}$ without nonzero direct summands from $\mathrm{add}(P)[d]$.
Moreover, since $\Hom(P,P[d])=0$ and
$H^{[-d+1,0]}(F(P))\cong E_d$, the equivalence in Corollary~4.4
restricts to an equivalence
$\mathrm{add}(P)\xrightarrow{\sim}\mathrm{add}(E_d).$
Thus $M$ and $Q$ determine $S'$ and $R$, respectively,
up to isomorphisms. This gives a bijection between the
isomorphism classes of basic objects in $P^{[0,d]}$ and
basic pairs over $E_d$.
It remains to show that $S$ is presilting if and only if
$(M,Q)$ is positive $\tau_{[d]}$-rigid.

We next show that $\rho_{\ast}\iota^{\ast}F(S')\in E_d^{[0,d]}$
is the minimal $\mathrm{add}(E_d)$-presentation
$p(M)$ of $M$.
By Proposition \ref{funiso}, we have
\[
  \sigma^{\geq -d+1}(\rho_{\ast}\iota^{\ast}F(S'))\cong\sigma^{\geq -d+1}(\rho_{\ast}\sigma^{\leq 0}(\iota^{\ast}F(S')))\cong M.
\]
Thus, it suffices to show that $\rho_{\ast}\iota^{\ast}F(S')$
has no nonzero direct summands in $\mathrm{add}(E_d)[d]$.
Suppose that $\rho_{\ast}\iota^{\ast}F(S')$ has a nonzero direct summand
$U[d]\in\operatorname{add}(E_d)[d]$. Let $\alpha$ and $\beta$ be the inclusion and projection morphisms, respectively. Then
$\beta\alpha=1_{U[d]}$ and $\alpha\beta:\rho_{\ast}\iota^{\ast}F(S')\to\rho_{\ast}\iota^{\ast}F(S')$ is an idempotent morphism.
Since $H^0(\rho)$ is an isomorphism,
$\rho_{\ast}$ restricts to an equivalence $\mathrm{add}(E_0)\xrightarrow{\sim}\mathrm{add}(E_d)$.
Thus we can write $U\cong\rho_{\ast}U'$ for some
$U'\in\mathrm{add}(E_0)$.
By Lemma \ref{rhofull}, $\alpha$ and $\beta$ can be lifted to the morphisms $U'[d]\xrightarrow{\alpha'}\iota^{\ast}F(S')$ and $\iota^{\ast}F(S')\xrightarrow{\beta'}U'[d]$, respectively.
Since $\rho_{\ast}$ is faithful on $\mathrm{add}(E_0)[d]$
and $\rho_{\ast}(\beta'\alpha')=\beta\alpha=1_{U[d]}$, we have $\beta'\alpha'=1_{U'[d]}$.
Hence $\alpha'\beta'$ is an idempotent morphism
with the image isomorphic to $U'[d]$.
By \eqref{perequ} and the triangle equivalence $\iota^{\ast}$,
we get a nonzero direct summand of $S'$ in
$\operatorname{add}(P)[d]$, which  contradicts the choice of $S'$.
Thus, we conclude that $\rho_{\ast}\iota^{\ast}F(S')\cong p(M)$.
Moreover, since $\iota^{\ast}F(R)\in \mathrm{add}(E_0)\subseteq D(E_0)^{\leq 0}$
and $\rho_{\ast}\iota^{\ast}F(R)\in \mathrm{add}(E_d)\subseteq D(E_d)^{\geq-d+1}$,
by Proposition \ref{funiso}, we have
$Q\cong \sigma^{\geq -d+1}\rho_{\ast}(\sigma^{\leq 0}\iota^{\ast}F(R))\cong\rho_{\ast}\iota^{\ast}F(R)$.
Consequently, we get
$\rho_*\iota^*F(S)\cong p(M)\oplus Q[d].$

Finally, by Propositions \ref{E0Ed} and \ref{funiso}, we have
\[\rho^{\ast}M\cong \rho^{\ast}(L(\sigma^{\geq -d+1}_PS))
\cong\iota^{\ast}F(\sigma^{\geq -d+1}_PS)\cong\sigma^{\geq -d+1}(\iota^{\ast}F(S)).\]
Consider the truncation triangle
\[
\sigma^{\leq-d}\iota^{\ast}F(S)\to\iota^{\ast}F(S)\to\rho^{\ast}M\to(\sigma^{\leq-d}\iota^{\ast}F(S))[1].
\]
Since $\iota^{\ast}F(S)\in E_0^{[0,d]}$, using the same argument as
in the proof of Lemma \ref{rhofull}, we get
\[
\Hom(\iota^{\ast}F(S),(\sigma^{\leq-d}\iota^{\ast}F(S))[i])=0
\]
for all $i\geq 1$.
Applying $\Hom(\iota^{\ast}F(S),-)$
to the above triangle, and using \eqref{perequ} and the adjunction
$\rho_{\ast}\dashv\rho^{\ast}$, we obtain
\[
\begin{aligned}
  \Hom(S,S[i])&\cong\Hom(\iota^{\ast}F(S),\iota^{\ast}F(S)[i])\\
  &\cong\Hom(\iota^{\ast}F(S),\rho^{\ast}M[i])\cong \Hom(p(M)\oplus Q[d],M[i])
\end{aligned}
\]
for all $i\geq 1$.
For any $N\in d\text{-}\mod E_d$ and $i\geq 1$,
by \cite[Lemma 4.3]{HZ26}, we have
\[
\Hom(p(M)\oplus Q[d],N[i])\cong \mathbb{D}\Hom(N,\tau_{[d]}M[1-i])\oplus \Hom(Q,N[i-d]),
\]
where $\mathbb{D}:=\mathrm{Hom}_{\mathbb{K}}(-,\mathbb{K})$ denotes the $\mathbb{K}$-linear duality.
As $i$ ranges over all positive integers, $1-i$ ranges
over all nonpositive integers.
Moreover, since $Q\in\mathrm{add}(E_d)$ and
$N\in d\text{-}\mod E_d$, we have $\Hom(Q,N[j])=0$ for all $j\notin[-d+1,0]$.
Hence, we obtain
\begin{equation}\label{orthequ}
  (p(M)\oplus Q[d])^{\perp_{>0}}\cap d\text{-}\mathrm{mod}\,E_d
  ={}^{\perp_{\leq 0}}(\tau_{[d]}M)
  \cap Q^{\perp_{\leq 0}}\cap d\text{-}\mathrm{mod}\,E_d.
\end{equation}
Taking $N=M$, we get that $S$ is presilting if and only if
$M\in{}^{\perp_{\leq 0}}(\tau_{[d]}M)
  \cap Q^{\perp_{\leq 0}}$,
equivalently, $(M,Q)$ is a positive
$\tau_{[d]}$-rigid pair.
Therefore, we complete the proof.
\end{proof}

\begin{lemma}\label{siltcomplete}
Suppose that $(d+1)\text{-}\mathrm{silt}\,P$ is finite.
Then every presilting object $S\in P^{[0,d]}$ is a direct summand
of a silting object in $P^{[0,d]}$.
\end{lemma}
\begin{proof}
Let $P'$ be any silting object of $\mathcal C$ such that
$(d+1)\text{-}\mathrm{silt}\,P'$ is finite, and let
$S\in {P'}^{[0,d]}$ be a presilting object.
We will show that $S$ is a direct summand of a silting
object in ${P'}^{[0,d]}$ by induction on $d$.

For $d=1$, using \cite[Lemma 4.2]{IJY14}, we get a silting completion of $S$ in $P'^{[0,1]}$.
Suppose that $d\geq 2$. Since $S\in P'^{[0,d]}$, we have $P'\geq S\geq P'[d]$.
Among the objects $Q\in 2\text{-}\mathrm{silt}\,P'$
satisfying $Q\geq S$, choose a minimal one. Such a choice is possible
because $2\text{-}\mathrm{silt}\,P'\subseteq(d+1)\text{-}\mathrm{silt}\,P'$ is finite.
By \cite[Proposition 2.8]{AM17}, we have $Q\geq S\geq Q[d-1]$.
Hence, by \cite[Proposition~2.9(a)]{AM17}, we get $S\in Q^{[0,d-1]}$.
Since $P'\geq Q\geq P'[1]$, we have that $d\text{-}\mathrm{silt}\,Q\subseteq(d+1)\text{-}\mathrm{silt}\,P'$ is finite.
By the induction hypothesis applied to $Q$, there exists a
silting object $T\in Q^{[0,d-1]}\subseteq P'^{[0,d]}$ having $S$ as a direct summand. Taking $P'=P$,
we finish the proof.
\end{proof}

Using Proposition \ref{presilting-rigid} and Lemma \ref{siltcomplete}, we immediately obtain the following generalization of \cite[Corollary~2.9]{DIJ19}.

\begin{corollary}
The following conditions are equivalent.
\begin{enumerate}
    \item[\rm{(i)}] The poset $(d+1)\text{-}\mathrm{silt}\,P$ is finite.
    \item[\rm{(ii)}] There are only finitely many basic presilting objects in $P^{[0,d]}$ up to isomorphisms.
    \item[\rm{(iii)}] There are only finitely many basic positive $\tau_{[d]}$-rigid pairs over $E_d$ up to isomorphisms.
\end{enumerate}
\end{corollary}

For any $M\in d\text{-}{\rm mod} E_d$, denote by $\mathrm{Fac}_d(M)$ the subcategory of
$d$-factors of $\mathrm{add}(M)$ (cf. \cite[Definition 1.13]{Z24}).
According to \cite[Definition 4.5]{Z24} and \cite[Definition 4.5(c)]{HZ26}, a positive $\tau_{[d]}$-rigid pair $(M,Q)$ is called {\em $\tau_{[d]}$-tilting} if
\[
  \mathrm{Fac}_d(M)
  = {}^{\perp_{\leq 0}}(\tau_{[d]}M)
  \cap Q^{\perp_{\leq 0}}\cap d\text{-}\mathrm{mod}\,E_d.
\]
When $d=1$, the $\tau_{[d]}$-tilting pairs coincide with the classical support
$\tau$-tilting pairs over $H^0(E)$ in the sense of \cite{AIR14}.
Denote by $\tau_{[d]}\text{-}\mathrm{tiltp}\,E_d$ the poset of
isomorphism classes of basic $\tau_{[d]}$-tilting pairs, where for any $\tau_{[d]}$-tilting pairs $(M,Q), (M',Q')$, define
$(M,Q)\leq(M',Q')$ if and only if
$\operatorname{Fac}_d(M)\subseteq\operatorname{Fac}_d(M')$.
As shown in the proof of \cite[Proposition 4.9]{HZ26}, the second component $Q$
of a basic $\tau_{[d]}$-tilting pair $(M,Q)$ is uniquely determined by $M$ up to isomorphism.

In what follows, we will show that the bijection in Proposition \ref{presilting-rigid} restricts to
an isomorphism of posets between $(d+1)$-term silting objects
and $\tau_{[d]}$-tilting pairs.
This generalizes both the correspondence between two-term silting
objects and support $\tau$-tilting modules
in~\cite[Theorem~4.6]{IJY14} and the correspondence between
$(d+1)$-term silting complexes and $\tau_{[d]}$-tilting pairs
over finite-dimensional algebras in~\cite[Theorem~4.7]{Z24}.

\begin{theorem}\label{sisotau}
The bijection $\varphi$ in Proposition~4.6 restricts to an
isomorphism of posets
\[
  (d+1)\text{-}\mathrm{silt}\,P
  \xrightarrow{\sim}
  \tau_{[d]}\text{-}\mathrm{tiltp}\,E_d.
\]
\end{theorem}

\begin{proof}
  By Proposition \ref{funiso}, there is a natural isomorphism of additive functors $$H^{[-d+1,0]}\circ F\cong L\circ\sigma_P^{\geq -d+1}.$$ 
  By Remark \ref{confandST}, applying \cite[Theorem 3.11]{HZ26}, we have the following isomorphism of posets
  \begin{equation}\label{smdpxtg}(d+1)\text{-}\mathrm{silt}\,P\xrightarrow{\sim}{\rm f.}s\text{-}{\rm tors}\,\mathcal{H}^d_P,
  \quad
  S\mapsto  {\mathcal{T}^{\leq 0}_S}\cap \mathcal{H}^d_P.\end{equation}
Using \eqref{smdpxtg}, \eqref{EtoE0} and Corollaries \ref{TtoE}, \ref{E0toEd},
  we obtain the poset isomorphism
  \[
  (d+1)\text{-}{\rm silt }P\xrightarrow{\sim}{\rm f.}s\text{-}{\rm tors}\,d\text{-}\mod E_d,
  \quad
  S\mapsto L( {\mathcal{T}^{\leq 0}_S}\cap \mathcal{H}^d_P).
  \]
Since $E_d$ is a proper non-positive dg algebra and $E_d\in d\text{-}\mathrm{mod}\,E_d$, using
  \cite[Corollary 4.1 and Proposition 4.9]{HZ26}, we get the poset isomorphism
  \[
  \tau_{[d]}\text{-}\mathrm{tiltp}\,E_d
  \xrightarrow{\sim}
  {\rm f.}s\text{-}{\rm tors}\,d\text{-}\mod E_d,
  \quad (M,Q)\mapsto\operatorname{Fac}_d(M).
  \]
  For any $S\in(d+1)\text{-}\mathrm{silt}\,P$,
  let $(M,Q)\in\tau_{[d]}\text{-}\mathrm{tiltp}\,E_d$ such that $\operatorname{Fac}_d(M)=L( {\mathcal{T}^{\leq 0}_S}\cap \mathcal{H}^d_P)$.
  We first identify $M$ by comparing the $\mathbb E$-projective
  objects in the corresponding $s$-torsion classes.
  By \cite[Proposition 2.12(c)]{WZ25}, $\operatorname{add}(M)$ is precisely the subcategory of $\mathbb E$-projective objects in $L( {\mathcal{T}^{\leq 0}_S}\cap \mathcal{H}^d_P)$.
  Moreover, it also follows from the proof of \cite[Proposition 2.12(c)]{WZ25} that
  ${\rm add}(\sigma_P^{\geq-d+1}(S))$ coincides with the subcategory of $\mathbb{E}$-projective objects of $ {\mathcal{T}^{\leq 0}_S}\cap \mathcal{H}^d_P$. On the other hand,
by Corollary \ref{TtoE}, the triangle equivalence $\iota^{\ast}$
  and Proposition \ref{E0Ed} with $i=1$, the functor $L$ restricts to an equivalence $\mathcal{H}_P^d\xrightarrow{\sim}d\text{-}\mod E_d$ and
  there is a natural isomorphism
  $\mathbb{E}(X,Y)\xrightarrow{\sim}\mathbb{E}(L(X),L(Y))$
  for any $X,Y\in \mathcal{H}_P^d$. 
  In particular, an object $X$ is $\mathbb E$-projective in $ {\mathcal{T}^{\leq 0}_S}\cap \mathcal{H}^d_P$ if and only if
  $L(X)$ is $\mathbb E$-projective in $L( {\mathcal{T}^{\leq 0}_S}\cap \mathcal{H}^d_P)$.
  Hence, we obtain
  $\operatorname{add}(L(\sigma_P^{\geq -d+1}(S)))
    = \operatorname{add}(M).$
  Since $S$ is basic, it follows from
  \cite[Proposition 3.5]{HZ26} that $\sigma_P^{\geq -d+1}(S)$
  is also basic. Thus, $L(\sigma_P^{\geq -d+1}(S))$ and $M$ are
  basic objects with the same additive closure. It follows that
  $ L(\sigma_P^{\geq -d+1}(S))\cong M,$ and then $M\cong H^{[-d+1,0]}( F(S))$.
  
  It remains to identify $Q$. Write $S=S'\oplus R[d]$ as in the
  proof of Proposition~4.6 and set $Q'=H^{[-d+1,0]}(F(R))$.
  By Proposition \ref{presilting-rigid}, $(M,Q')$ is a basic positive $\tau_{[d]}$-rigid pair.
  Moreover, as shown in its proof, we have
  $\rho_{\ast}\iota^{\ast}F(S)\cong p(M)\oplus Q'[d].$
  For any $X\in\mathcal H_P^d$, we have $\rho^*L(X)\cong\iota^*F(X)$ by Proposition \ref{E0Ed}.
  Hence, by \eqref{ffC} and the adjunction $\rho_{\ast}\dashv\rho^{\ast}$, for any $i>0$, we obtain
  \[
  \Hom(S,X[i])\cong \Hom(\iota^{\ast}F(S),\rho^{\ast}L(X)[i])\cong \Hom(p(M)\oplus Q'[d],L(X)[i]).
  \]
  Consequently, we get
  \[
  \begin{aligned}
    \operatorname{Fac}_d(M)
    &= L( {\mathcal{T}^{\leq 0}_S}\cap \mathcal{H}^d_P)= (p(M)\oplus Q'[d])^{\perp_{>0}}
    \cap d\text{-}\mathrm{mod}\,E_d\\
    &= {}^{\perp_{\leq 0}}(\tau_{[d]}M)\cap (Q')^{\perp_{\leq 0}}
    \cap d\text{-}\mathrm{mod}\,E_d,
  \end{aligned}
  \]
  where the last equality follows from \eqref{orthequ}.
  Thus, $(M,Q')$ is a basic $\tau_{[d]}$-tilting pair.
  By the uniqueness of the second component, we conclude that
  $ Q\cong Q'=H^{[-d+1,0]}(F(R)).$
  Hence, $\varphi(S)=(M,Q)$, and we finish the proof.
\end{proof}

For any object $X$, let $|X|$ denote the number of isomorphism
classes of indecomposable direct summands of $X$.

\begin{corollary}\label{cor:rigid-pair-completion}
Suppose that $(d+1)\text{-}\mathrm{silt}\,P$ is finite.
Then every basic positive $\tau_{[d]}$-rigid pair over $E_d$ is
a direct summand of a basic $\tau_{[d]}$-tilting pair over $E_d$.
Moreover, a basic positive $\tau_{[d]}$-rigid pair $(M,Q)$ over $E_d$
is a $\tau_{[d]}$-tilting pair if and only if $|M|+|Q|=|P|$.
\end{corollary}

\begin{proof}
Let $(M,Q)$ be a basic positive $\tau_{[d]}$-rigid pair over $E_d$.
By Proposition~\ref{presilting-rigid}, we have $\varphi(S)=(M,Q)$ for some basic
presilting object $S\in P^{[0,d]}$. By Lemma~\ref{siltcomplete}, $S$ is a direct
summand of a basic silting object $T\in P^{[0,d]}$.
Since $\varphi$ preserves direct sum decompositions, $(M,Q)$ is a
direct summand of $\varphi(T)$, which is a basic $\tau_{[d]}$-tilting
pair by Theorem~\ref{sisotau}.

Since $S$ is a direct summand of the basic silting object $T$,
it follows from~\cite[Corollary~2.28]{AI12} that $S$ is silting
if and only if $|S|=|P|$. Then the second assertion follows from
Theorem~\ref{sisotau} and the equality $|S|=|M|+|Q|$.
\end{proof}

By Theorem~\ref{sisotau}, the silting poset and the corresponding
$\tau_{[d]}$-tilting poset are simultaneously finite.
Now, let us characterize this finiteness in terms of $s$-torsion classes
and bounded $t$-structures.
The following gives higher order analogues of the finiteness
criteria in \cite[Theorem~3.8]{DIJ19}
and \cite[Corollary~7.6]{AMY19}.

We order the bounded \(t\)-structures on \(\mathcal D\) by inclusions of aisles.
Denote by \(t\text{-}\mathrm{str}_P^d(\mathcal D)\)  the poset of \(t\)-structures $(\mathcal{U},\mathcal{V})$
such that $\mathcal D_P^{\leq -d} \subseteq \mathcal U \subseteq \mathcal D_P^{\leq 0},$
and by \(\mathrm{a.}t\text{-}\mathrm{str}_P^d(\mathcal D)\)  its subposet of algebraic
\(t\)-structures.

\begin{corollary}\label{finiteness}
The following conditions are equivalent.
\begin{enumerate}
  \item[\rm{(i)}] The poset \((d+1)\text{-}\mathrm{silt}\,P\) is finite.
  \item[\rm{(ii)}] The poset \(\tau_{[d]}\text{-}\mathrm{tiltp}\,E_d\) is finite.
  \item[\rm{(iii)}] The poset \(s\text{-}\mathrm{tors}\,\mathcal{H}^d_P\) is finite.
  \item[\rm{(iv)}] The poset \(t\text{-}\mathrm{str}_P^d(\mathcal{D})\) is finite.
  \item[\rm{(v)}] Every \(t\)-structure in
    \(t\text{-}\mathrm{str}_P^d(\mathcal D)\) is algebraic.
  \item[\rm{(vi)}] Every \(s\)-torsion class in \(\mathcal H_P^d\)
    is functorially finite.
  \item[\rm{(vii)}] For every \(t\in t\text{-}\mathrm{str}_P^d(\mathcal{D})\),
    the heart \(\mathcal H_t\) has a projective generator.
  \item[\rm{(viii)}] For every \(t\in t\text{-}\mathrm{str}_P^d(\mathcal{D})\),
  the \(d\)-extended heart \(\mathcal H_t^d\) has an $\mathbb{E}$-projective generator.
\end{enumerate}
When these conditions hold, the posets in \(\mathrm{(i)}\)--\(\mathrm{(iv)}\) are isomorphic.
\end{corollary}

\begin{proof}
We prove the implications in the order indicated below.
\[
\xymatrix@C=3.5em@R=2.5em{
  & \mathrm{(vii)} \ar@{=>}[d]^{(9)}
  & \mathrm{(viii)} \ar@{=>}[l]_{(8)} \\
  \mathrm{(ii)} \ar@{<=>}[r]^{(1)}
  & \mathrm{(i)} \ar@{=>}[r]^{(6)}
                 \ar@{<=>}[d]^(.31){(3)}^(.69){(5)}
  & \mathrm{(v)} \ar@{=>}[u]_{(7)}
                 \ar@{<=>}[d]^{(4)} \\
  \mathrm{(iii)} \ar@{<=>}[r]^{(2)}
  & \mathrm{(iv)}
  & \mathrm{(vi)}
}
\]
Using Theorem \ref{sisotau}, we conclude that \(\mathrm{(i)}\Leftrightarrow\mathrm{(ii)}\).
By \cite[Proposition 1.9]{Z24}, there is a poset isomorphism
\[
t\text{-}\mathrm{str}_P^d(\mathcal D)\xrightarrow{\sim}s\text{-}\mathrm{tors}\,\mathcal H_P^d,
\quad
(\mathcal U,\mathcal V)\mapsto\mathcal U\cap\mathcal H_P^d.
\]
Thus, we get that \(\mathrm{(iii)}\Leftrightarrow\mathrm{(iv)}\).
By \cite[Proposition 3.9]{Fus26} and \cite[Lemma 4.1]{AMY19},
we obtain an injective map of posets
\[
  \psi: (d+1)\text{-}\mathrm{silt}\,P
  \to t\text{-}\mathrm{str}_P^d(\mathcal D),
  \quad
  S\mapsto t_S:=(\mathcal D_S^{\leq 0},\mathcal D_S^{\geq 0}),
\]
whose image is just \(\mathrm{a.}t\text{-}\mathrm{str}_P^d(\mathcal D)\).
Hence, we get that \(\mathrm{(iv)}\Rightarrow\mathrm{(i)}\).
Since $\mathcal H_P^d\subseteq\mathcal D$, the isomorphism in \eqref{smdpxtg}
induces an injective map of posets
\[
  \phi\colon (d+1)\text{-}\mathrm{silt}\,P
  \to s\text{-}\mathrm{tors}\,\mathcal H_P^d,
  \quad
  S\mapsto \mathcal{D}^{\leq 0}_S\cap\mathcal H_P^d,
\]
whose image is \(\mathrm{f.}s\text{-}\mathrm{tors}\,\mathcal H_P^d\).
Combining these correspondences, we obtain the following commutative
diagram of posets
\begin{equation}\label{commdia}
\xymatrix@C=4em@R=1.2em{
  & t\text{-}\mathrm{str}_P^d(\mathcal D) \ar[dd]^{\cong} \\
  (d+1)\text{-}\mathrm{silt}\,P
    \ar@{>->}[ur]^{\psi}
    \ar@{>->}[dr]_{\phi}
  & \\
  & s\text{-}\mathrm{tors}\,\mathcal H_P^d
}
\end{equation}
where \(\operatorname{Im}({\psi})=\mathrm{a.}t\text{-}\mathrm{str}_P^d(\mathcal D)\)
and \(\operatorname{Im}(\phi)=\mathrm{f.}s\text{-}\mathrm{tors}\,\mathcal H_P^d\).
Thus, we obtain that \(\mathrm{(v)}\Leftrightarrow\mathrm{(vi)}\).

Assume $\mathrm{(i)}$ holds, and let $\mathcal U$ be the aisle of a $t$-structure in $t\text{-}\mathrm{str}_P^d(\mathcal{D})$.
Choose a minimal algebraic $t$-structure $t_S$
for some $S\in (d+1)\text{-}\mathrm{silt}\,P$ such that
\[
\mathcal U\subseteq\mathcal D_S^{\leq 0}\subseteq\mathcal D_P^{\leq 0}.
\]
Suppose $\mathcal U\subsetneq\mathcal D_S^{\leq 0}$, then
\cite[Proposition 7.8]{AMY19} gives a left mutation $S'$ of $S$
such that
\[
  \mathcal U\subseteq\mathcal D_{S'}^{\leq 0}\subsetneq\mathcal D_S^{\leq 0}.
\]
Thus, $t_{S'}$ is algebraic and still belongs to $t\text{-}\mathrm{str}_P^d(\mathcal{D})$,
contradicting the minimality of $t_S$.
Hence, we conclude that $\mathcal U=\mathcal D_S^{\leq 0}$.
This proves (iv) and shows that the map
$\psi$ is surjective.
So, we also get (v). That is, we have  \(\mathrm{(i)}\Rightarrow\mathrm{(iv)}\) and  \(\mathrm{(i)}\Rightarrow\mathrm{(v)}\).

Assume (v) holds and fix \(t\in t\text{-}\mathrm{str}_P^d(\mathcal D)\).
Then \(t=t_S\) for some \(S\in(d+1)\text{-}\mathrm{silt}\,P\).
By Remark \ref{confandST}(1), ${\rm add}(P)$ and \({\rm add}(S)\) are contravariantly finite in \(\mathcal T\).
Then by \cite[Lemma 5.1]{AMY19}, \((\mathcal T_S^{\leq 0},\mathcal T_S^{\geq 0})\) is a \(t\)-structure on \(\mathcal T\).
Taking \(\mathcal P=\mathcal S=\mathrm{add}(S)\) in the proof of
\cite[Proposition~2.12(a),(c)]{WZ25}, we obtain that
\(\sigma_S^{\geq 1-d}S\) is an $\mathbb E$-projective generator of \(\mathcal H_t^d\).
Thus, we get (viii), i.e. we have \(\mathrm{(v)}\Rightarrow\mathrm{(viii)}.\)

Assume (viii) holds and let $t\in t\text{-}\mathrm{str}_P^d(\mathcal D)$.
Choose an $\mathbb E$-projective generator $U$ of $\mathcal H_t^d$ and let \(X\in\mathcal H_t\).
Applying \(\Hom(-,X[1])\) to the truncation
triangle
\[
\sigma_t^{\leq-1}(U)\to U\to H_t^0(U)\to\sigma_t^{\leq-1}(U)[1],
\]
we get an injection
\[
  \operatorname{Hom}_{\mathcal D}(H_t^0(U),X[1])
  \rightarrowtail \operatorname{Hom}_{\mathcal D}(U,X[1])
  = \mathbb E(U,X)=0,
\]
where the vanishing follows from the \(\mathbb E\)-projectivity of \(U\).
Thus, \(H_t^0(U)\) is projective.
Since \(U\) is an $\mathbb{E}$-projective generator of \(\mathcal H_t^d\),
there is a triangle
\[
  Z \to U' \to X \to Z[1]
\]
with \(U'\in\rm{add}(U)\) and $Z\in\mathcal H_t^d$.
As \(H_t^1(Z)=0\), applying \(H_t^0\) gives an epimorphism
\(H_t^0(U')\twoheadrightarrow X\) with
\(H_t^0(U')\in\operatorname{add}(H_t^0(U))\).
Hence, \(H_t^0(U)\) generates \(\mathcal H_t\), i.e.  $H_t^0(U)$ is a projective generator of $\mathcal H_t$. This proves (vii), so we have \(\mathrm{(viii)}\Rightarrow\mathrm{(vii)}.\)

Now, it remains to show that (vii) implies (i).
By Remark \ref{KS}(3), we will prove by induction on $d$ that for any basic silting object $P'$ of $\mathcal{C}$, if (vii) holds for $P'$, then (i) holds for $P'$.
The case $d=1$ follows from \cite[Corollary 7.6]{AMY19}.
Suppose $d\geq 2$.
Since \(t\text{-}\mathrm{str}_{P'}^1(\mathcal D)\subseteq
t\text{-}\mathrm{str}_{P'}^d(\mathcal D)\),
the case $d=1$ implies that $2\text{-}\mathrm{silt}\,P'$ is finite.
Using the same minimality argument as in the proof of Lemma \ref{siltcomplete},
we obtain
\begin{equation}\label{siltinc}
  (d+1)\text{-}\mathrm{silt}\,P'
  \subseteq \bigcup_{Q\in 2\text{-}\mathrm{silt}\,P'}
                   d\text{-}\mathrm{silt}\,Q.
\end{equation}
For each \(Q\) in \eqref{siltinc}, by \cite[Lemma 4.1]{AMY19},
\(P'\geq Q\geq P'[1]\) gives
$t\text{-}\mathrm{str}_Q^{d-1}(\mathcal D)
  \subseteq t\text{-}\mathrm{str}_{P'}^d(\mathcal D).$
Thus, (vii) holds for $t\text{-}\mathrm{str}_Q^{d-1}(\mathcal D)$.
By the induction hypothesis, each $d\text{-}\mathrm{silt}\,Q$ is finite.
Hence, we obtain that  $(d+1)\text{-}\mathrm{silt}\,P'$ is finite.
Taking $P'=P$, we get (i), i.e. \(\mathrm{(vii)}\Rightarrow\mathrm{(i)}.\)

Finally, the asserted poset isomorphisms follow from the commutative
diagram \eqref{commdia} and Theorem \ref{sisotau}. Therefore, we complete the proof.
\end{proof}

\section*{Use of AI}
AI was used as an auxiliary tool to survey the literature, improve the exposition and correct grammatical and typographical errors. We take full responsibility for the mathematical content of this paper.

\section*{Acknowledgments}
This work is partially supported by the National Natural Science Foundation of China (No. 12271257) and the Natural Science Foundation of Jiangsu Province of China (No. BK20240137).

\end{document}